\documentclass[11pt,letterpaper]{article}
\usepackage{amsmath,amsfonts,amssymb}
\usepackage{graphicx,tikz}
\usepackage[sort]{natbib}
\usepackage{booktabs,array,float}
\usepackage{xurl}
\usepackage[hidelinks]{hyperref}
\newcommand{\coln}{\hspace*{-6pt}{\bf :}}
\newtheorem{theorem}{Theorem}
\newtheorem{lemma}{Lemma}
\newtheorem{corol}{Corollary}
\newtheorem{property}{Property}
\newcommand{\Theorem}[1]{\begin{theorem}\coln~#1\end{theorem}}
\newcommand{\Lemma}[1]{\begin{lemma}\coln~#1\end{lemma}}

\newcommand{\proof}[1]{\noindent\textbf{Proof: }#1\hfill~$\Box$}
\newcommand{\doi}[1]{\href{https://doi.org/#1}{\nolinkurl{#1}}}
\newcommand{\archive}[1]{\href{https://doi.org/10.5281/zenodo.#1}{\nolinkurl{10.5281/zenodo.#1}}}
\newcommand{\R}{\mathbb{R}}
\begin{document}
\title{\bf Exact Optimality and Finite Attainment of the Planar $p$-Center Problem in the Unit Square for $p\leq10$}
\author{Pawel Kalczynski$^{1}$\quad Zvi Drezner$^{1}$\quad Jack Brimberg$^{2}$\\[5pt]
\small $^{1}$College of Business and Economics, California State University-Fullerton\\
\small Fullerton, CA 92834, U.S.A.\\
\small \texttt{pkalczynski@fullerton.edu} (corresponding author), \texttt{zdrezner@fullerton.edu}\\[4pt]
\small $^{2}$Dept. of Mathematics \& Computer Science, Royal Military College of Canada\\
\small Kingston, ON, Canada; \texttt{Jack.Brimberg@rmc.ca}}
\date{}
\maketitle
\begin{abstract}
The planar $p$-center problem in a unit square is equivalent to covering the square by $p$ congruent closed disks of minimum radius. We establish the exact optimal radii for $1\leq p\leq10$ and show that a finite demand set attains the area optimum if and only if $p\in\{1,2,3,4,7\}$. The respective minimum attaining cardinalities are $2,5,16,5,16$. The results are supported by mathematical proofs and publicly archived formal verification certificates.
\end{abstract}
\noindent\textbf{Keywords:} Facility location; planar $p$-center; disk covering; finite attainment.

\section*{Problem and results}
The $p$-center location problem in an area \citep{SD96} is equivalent to the geometric problem of covering that area with $p$ congruent disks of minimum radius. Let $Q=[0,1]^2$. For any nonempty compact $S\subseteq Q$, define
\begin{equation}\label{defR}
R_p(S)=\min_{(f_1,\ldots,f_p)\in Q^p}\ \max_{v\in S}\ \min_{1\leq j\leq p}\|v-f_j\|,\qquad r_p=R_p(Q),
\end{equation}
where $\|\cdot\|$ is the Euclidean norm. Projection onto $Q$ cannot increase any distance to $S$, so unrestricted planar facility locations give the same optimum. For every nonempty finite $V\subseteq Q$, $R_p(V)\leq r_p$. If $R_p(V)=r_p$, we call $V$ an attaining set and define
\begin{equation}\label{defm}
m_p=\min\{|V|:V\subseteq Q,\ 0<|V|<\infty,\ R_p(V)=r_p\},
\end{equation}
with $m_p=\infty$ if no such set exists. Finite-demand lower bounds are central to area $p$-center algorithms \citep{Liu22}.

\Theorem{\label{classification}For $1\leq p\leq10$, the values of $r_p$ and $m_p$ are given in Table~\ref{results}. In particular, finite attainment occurs precisely for $p\in\{1,2,3,4,7\}$.}
The proofs are given in Appendices A--J.

\newpage
\begin{table}[H]
\centering
\caption{Exact radii, finite attainment, and proof archives.}\label{results}
\small
\setlength{\tabcolsep}{6pt}
\renewcommand{\arraystretch}{1.17}
\begin{tabular}{@{}rclcl@{}}
\toprule
$p$ & $r_p$ & Approximation & $m_p$ & Proof archive (version 1.0.0)\\
\midrule
1 & $\sqrt{2}/2$ & $0.707106781187$ & 2 & Elementary\\
2 & $\sqrt{5}/4$ & $0.559016994375$ & 5 & \archive{25078428}\\
3 & $\sqrt{65}/16$ & $0.503891109269$ & 16 & \archive{25078430}\\
4 & $\sqrt{2}/4$ & $0.353553390593$ & 5 & Elementary\\
5 & $\alpha_5$ & $0.326160584004$ & $\infty$ & \archive{25078432}\\
6 & $\alpha_6$ & $0.298727062237$ & $\infty$ & \archive{25078435}\\
7 & $(\sqrt{7}-1)/6$ & $0.274291885177$ & 16 & \archive{25078437}\\
8 & $\alpha_8$ & $0.260300105887$ & $\infty$ & \archive{25078439}\\
9 & $\alpha_9$ & $0.230636927820$ & $\infty$ & \archive{25078443}\\
10 & $(4\sqrt{3}-3)/18$ & $0.218233512793$ & $\infty$ & \archive{25078445}\\
\bottomrule
\end{tabular}
\end{table}
Here $\alpha_5$ is the smallest positive root of
\[
65536r^6+8192r^5+256r^4-10240r^3+352r^2-672r+425=0
\]
\citep[Theorem 5]{HM97}. The exact algebraic numbers $\alpha_6$ and $\alpha_8$ are the isolated roots of the degree-52 and degree-28 polynomials in Appendices~\ref{app:p6} and \ref{app:p8}; $\alpha_9=\sqrt{t}$ for the unique isolated system solution in Appendix~\ref{app:p9}. The isolating intervals for $\alpha_6$ and $\alpha_8$ are respectively $[0.2987270622369191,0.2987270622369192]$ and $[0.26030010588,0.2603001059]$. The exact definitions are fixed by the cited archives; the proofs are given in Appendices A--J.

\section*{Previous results and contributions}
\citet{TG95} constructed coverings for $p\leq10$. Global optimality for $p\leq4$ was established in \citet{SD96}; \citet{HM97} established the optima for $p\leq5$ and $p=7$. \citet{MS96} improved the six- and eight-disk coverings, and \citet{MS00} extended the investigation to rectangles. \citet{NO00} improved the nine-disk covering and reported high-precision radii for all ten cases. For $p=6$, \citet{Messine19} and \citet{CHM22} reported global optimality via mathematical programming; \citet{CM25} provided a certified numerical enclosure for the square configuration, $[0.298727056525,0.298727080227]$. \citet{F6,F8,F9,F10} lists concurrent AI-assisted preprints claiming optimality and uniqueness for $p=6,8,9,10$; their proofs have not been assessed here. Configuration uniqueness is distinct from uniqueness of an algebraic root or of a minimum attaining set; only explicitly proved uniqueness results are asserted here.

Table~\ref{contrib} distinguishes established or reported results from the contributions of this note. We found no earlier statement of the complete finite-attainment classification or the non-elementary minimum cardinalities in the literature reviewed. In particular, for $p=3$, a finite set $V\subseteq Q$ attains $r_3$ if and only if it contains
\[
V_3=(T\times\{0,1\})\cup(\{0,1\}\times T),\qquad T=\{0,1/8,1/2,7/8,1\}.
\]
Thus $V_3$ is the unique minimum-cardinality attaining set.

\newpage
\begin{table}[H]
\centering
\caption{Results in this note and their historical context.}\label{contrib}
\small
\renewcommand{\arraystretch}{1.08}
\begin{tabular}{@{}r >{\raggedright\arraybackslash}p{2.48in} >{\raggedright\arraybackslash}p{3.35in}@{}}
\toprule
$p$ & Prior area-radius result & Contribution of this note\\
\midrule
1 & Elementary optimum & Elementary attainment and minimality; no novelty claimed.\\
2 & Known optimum \citep{SD96,HM97} & Five-point attainment; formal minimum-cardinality proof.\\
3 & Known optimum \citep{SD96,HM97} & Exact characterization of attaining sets; minimality and uniqueness.\\
4 & Known optimum \citep{SD96,HM97} & Elementary attainment and minimality; no novelty claimed.\\
5 & Proven optimum \citep{HM97} & Finite nonattainment, using the published lower bound.\\
6 & Global optimization \citep{Messine19,CHM22}; certified enclosure \citep{CM25}; concurrent claim \citep{F6} & Independent exact algebraic global-optimality proof and finite nonattainment.\\
7 & Proven optimum \citep{HM97} & Sixteen-point attainment proof and global minimum-cardinality proof.\\
8 & Covering \citep{MS96}; concurrent claim \citep{F8} & Formal exact global optimality and finite nonattainment.\\
9 & Covering \citep{NO00}; concurrent claim \citep{F9} & Formal exact global optimality and finite nonattainment.\\
10 & Covering \citep{TG95}; concurrent claim \citep{F10} & Formal exact global optimality and analytical finite nonattainment.\\
\bottomrule
\end{tabular}
\end{table}

\section*{Verification and future research}
Clean-room checks used Lean and Mathlib, both version \texttt{v4.37.0-rc1} (exact revisions pinned in the archives). The audited theorems depend only on standard Lean axioms, except for the published lower bound of \citet{HM97} assumed for $p=5$. The elementary configuration-uniqueness arguments for $p=1,2,4$ are analytical. The attainment proof for $p=7$ and the nonattainment proof for $p=10$ are analytical; the $p=7$ minimality bound is formalized. The checks verify certificates, not their independent regeneration. Future research will seek analogous results for $p>10$.

\section*{Declarations}
\noindent\textbf{Funding.} No funding was received.\\
\textbf{Competing interests.} The authors report no competing interests.\\
\textbf{Data availability.} Proof sources, certificates and verification instructions are openly available at the version-specific DOIs in Table~\ref{results}. Original software is licensed under Apache 2.0 and designated mathematical documentation under CC BY 4.0.\\
\textbf{Generative AI use.} OpenAI ChatGPT (GPT-6.2) was used to help formulate the theorems and edit this note. Anthropic Claude Code (Claude Opus 5.5) was used to develop the proofs and check them with Lean, with the Lean and Mathlib versions specified above. The newly obtained mathematical results have not been verified by human mathematicians.

\clearpage
\appendix
\numberwithin{theorem}{section}
\numberwithin{lemma}{section}
\numberwithin{equation}{section}
\numberwithin{figure}{section}
\numberwithin{table}{section}
\section{The case \texorpdfstring{$p=1$}{p=1}}\label{app:p1}
\Theorem{\label{thm:p1}$r_1=\sqrt2/2$, $m_1=2$. The unique optimal area center is $(1/2,1/2)$; the minimum attaining sets are precisely the two pairs of opposite corners.}
\proof{The center of $Q$ covers $Q$ at radius $\sqrt2/2$. For $v=(0,0)$ and $w=(1,1)$, every center $f$ satisfies $\sqrt2=\|v-w\|\le\|v-f\|+\|w-f\|$. Equality at the optimum forces $f=(v+w)/2$. For any pair of points the optimal one-center radius is half their distance, attained at their midpoint. The only pairs in $Q$ at distance $\sqrt2$ are its diagonals. A singleton has radius zero.}

\section{The case \texorpdfstring{$p=2$}{p=2}}\label{app:p2}
\Theorem{\label{thm:p2}$r_2=\sqrt5/4$, $m_2=5$. Up to square symmetry and relabeling, the optimal area configuration is unique.}
\proof{The centers $(1/4,1/2),(3/4,1/2)$ of the two half-square rectangles give $r_2\le r=\sqrt5/4$. Let
\[
 V_2=\{(0,0),(1,0),(1,1),(1/2,1),(0,1/2)\}.
\]
In the order $(0,0),(1,1),(0,1/2),(1,0),(1/2,1),(0,0)$, each consecutive squared distance is at least $5/4=4r^2$. A cover at radius $s<r$ would give a two-coloring of this odd cycle, impossible. Hence $r\le R_2(V_2)\le r_2\le r$.

For minimality, let $q\in Q$ and $D(q)=\{z\in Q:\|z-q\|^2\ge5/4\}$. We show that $D(q)$ is contained in a disk of radius $1/2$. By reflection suppose $0\le q_x,q_y\le1/2$. If $z_x<1/2$, then $|z_x-q_x|\le1/2$ and $|z_y-q_y|\le1$; equality in both is necessary, forcing $q=(1/2,0)$ and $z=(0,1)$. The coordinate-swapped exception is $q=(0,1/2)$. For these exceptional $q$, $D(q)$ consists of the two opposite-edge corners, covered by their midpoint at radius $1/2$. Otherwise $z_x,z_y\ge1/2$ and $z_x^2+z_y^2\ge\|z-q\|^2\ge5/4$. Writing $s=z_x+z_y$, one has $s\ge3/2$, since
\[
 z_x^2+z_y^2\le(s-1/2)^2+1/4.
\]
Thus $\|z-(1,1)\|^2\le(2-s)^2\le1/4$.

Join two points by an edge if their squared distance is less than $5/4$. Every triple spans an edge: otherwise the two points far from its third point lie in one disk of radius $1/2$ and have distance at most $1$. On four vertices, either two disjoint edges exist or there is an isolated vertex. Indeed, if all edges intersect pairwise they are contained in a star or a triangle; a star leaves three independent vertices, and a triangle leaves an isolated vertex. In the first case the two pair midpoints give radius less than $r$; in the second case the isolated point and the disk covering its far region give radius at most $1/2$. Repetition of points handles smaller sets. Therefore $m_2=5$.

For configuration uniqueness, any two disks covering the four corners at radius $r$ must cover two adjacent corners each, since $2r<\sqrt2$. By symmetry the left and right disks have respective centers $(x_i,y_i)$, $i=1,2$. Let $h_i^-=\sqrt{r^2-y_i^2}$, $h_i^+=\sqrt{r^2-(1-y_i)^2}$ and $d_i=\min(h_i^-,h_i^+)$. The two corners in each disk imply $x_1\le d_1$ and $1-x_2\le d_2$. Its total covered length on the top and bottom edges is at most $2d_i+h_i^-+h_i^+$. Concavity gives $h_i^-+h_i^+\le2\sqrt{r^2-1/4}=1/2$, with equality only at $y_i=1/2$, and $2d_i\le h_i^-+h_i^+$. The two edges have total length 2, so all inequalities must be equalities. Consequently $y_1=y_2=1/2$, $x_1=1/4$, $x_2=3/4$.}
\noindent\textit{Formal certificate.} The attainment and minimality arguments (with an equivalent reflected witness) are verified in \archive{25078428}, \nolinkurl{P2MinimalityStandalone_corrected.lean}, namespace \nolinkurl{P2ExactAttainment}: \nolinkurl{p2_exact_attainment}, \nolinkurl{four_cover_strict_sq}, \nolinkurl{at_most_four_strictly_better}, \nolinkurl{five_witness_is_cardinality_minimal}.

\clearpage
\section{The case \texorpdfstring{$p=3$}{p=3}}\label{app:p3}
\Theorem{\label{thm:p3}Let $T=\{0,1/8,1/2,7/8,1\}$ and $V_3=(T\times\{0,1\})\cup(\{0,1\}\times T)$. Then
\[
 r_3=\frac{\sqrt{65}}{16},\qquad
 R_3(V)=r_3\ \Longleftrightarrow\ V_3\subseteq V
\]
for every nonempty finite $V\subseteq Q$. Thus $m_3=16$, and $V_3$ is the unique minimum attaining set.}
\proof{Set $r=\sqrt{65}/16$ and
\[
 f_1=(1/2,1/16),\quad f_2=(1/4,9/16),\quad f_3=(3/4,9/16).
\]
The rectangles $[0,1]\times[0,1/8]$, $[0,1/2]\times[1/8,1]$, and $[1/2,1]\times[1/8,1]$ have circumradius $r$ and centers $f_1,f_2,f_3$; hence $r_3\le r$.

The integer set $W=8V_3$ has 16 points. Every six-element subset of $W$ contains a pair of squared distance at least 65. The following exact finite enumeration proves the claim (the number of subsets passing the test is $8008=\binom{16}{6}$):
\[
 \sum_{\substack{A\subseteq W\\ |A|=6}}
 \mathbf{1}\!\left\{\max_{u,v\in A}\|u-v\|^2\ge65\right\}=8008.
\]
For reproducibility, the enumeration consists of six increasing indices in the lexicographically ordered list $W$, testing the 15 squared distances for each choice. It is checked by the Lean declaration \nolinkurl{P3Attainment.six_points_contain_far_pair} (\archive{25078430}). A disk of radius less than $r$ contains at most five points of $V_3$ by the triangle inequality. Three such disks cannot cover all 16 points. Thus $R_3(V_3)=r_3=r$.

To prove necessity, strict convexity on each of the three rectangles shows that all points outside the following set have strict coverage (the common interior corner $(1/2,1/8)$ is strictly covered by $f_1$):
\[
 K_0=\{a,b,c,d,e,f,g\}=\{(0,0),(0,1/8),(0,1),(1/2,1),(1,0),(1,1/8),(1,1)\}.
\]
The three types of points in $V_3$, up to square symmetry, are $a,b,d$. If $V$ omits one of them, choose the corresponding row of Table~\ref{tab:p3descent}. Move $f_i$ to $f_i+\epsilon u_i$, $\epsilon>0$. The assigned center indices in the table satisfy
\[
 \|v-f_i\|^2=r^2,\qquad (v-f_i)\cdot u_i\ge1/16
 \quad(v\in K_0\text{ other than the omitted point}).
\]
For sufficiently small $\epsilon>0$ each such squared distance is strictly less than $r^2$. Every other point of the finite set retains strict coverage by continuity. A common positive $\epsilon$ exists by finiteness. Symmetry transports the argument to any omitted point of $V_3$. Conversely any set containing $V_3$ attains by monotonicity. The cardinality and uniqueness conclusions follow.}
\begin{table}[H]
\centering
\caption{Three displacement certificates; a dash denotes the omitted point.}\label{tab:p3descent}
\small
\begin{tabular}{c ccc ccccccc}\toprule
Omitted & $u_1$&$u_2$&$u_3$&$a$&$b$&$c$&$d$&$e$&$f$&$g$\\\midrule
$a$ & $(1,0)$ & $(-1,0)$ & $(0,1)$ & --&2&2&3&1&1&3\\
$b$ & $(0,-1)$ & $(0,1)$ & $(1,0)$ &1&--&2&2&1&3&3\\
$d$ & $(0,-1)$ & $(-1,0)$ & $(1,0)$ &1&2&2&--&1&3&3\\\bottomrule
\end{tabular}
\end{table}
\begin{figure}[H]
\centering
\begin{tikzpicture}[scale=4.0]
\draw[thick] (0,0) rectangle (1,1);
\draw[densely dashed] (0,0.125)--(1,0.125) (0.5,0.125)--(0.5,1);
\begin{scope}\clip (0,0) rectangle (1,1);
\foreach \x/\y in {0.5/0.0625,0.25/0.5625,0.75/0.5625}{\draw[gray] (\x,\y) circle[radius={sqrt(65)/16}];\fill[gray] (\x,\y) circle(0.65pt);}
\end{scope}
\foreach \x in {0,1}{\foreach \y in {0,0.125,0.5,0.875,1}{\fill (\x,\y) circle(0.85pt);}}
\foreach \y in {0,1}{\foreach \x in {0.125,0.5,0.875}{\fill (\x,\y) circle(0.85pt);}}
\end{tikzpicture}
\caption{Three-disk covering and the unique minimum attaining set $V_3$.}
\end{figure}
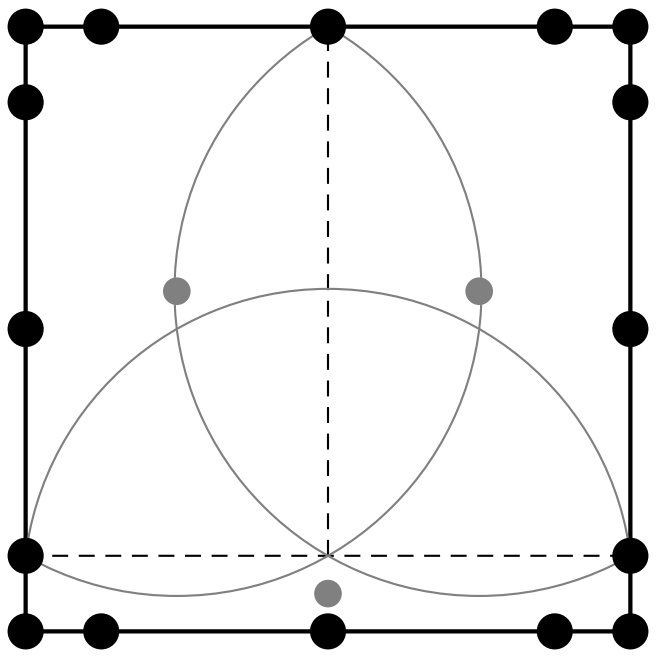
\noindent\textit{Formal certificate.} In \archive{25078430}, \nolinkurl{P3_Global_Minimality_Lean_Fixed.lean}, namespace \nolinkurl{P3Attainment}, the audited declarations \nolinkurl{exact_p3_attainment}, \nolinkurl{omitted_witness_strict_cover}, \nolinkurl{exact_attainment_iff_contains_witness}, \nolinkurl{minimum_attaining_cardinality}, and \nolinkurl{unique_minimum_attaining_set} establish the stated results.

\section{The case \texorpdfstring{$p=4$}{p=4}}\label{app:p4}
\Theorem{\label{thm:p4}$r_4=\sqrt2/4$, $m_4=5$. The optimal area configuration is unique up to relabeling.}
\proof{The four subsquares of side $1/2$ give a cover at radius $r=\sqrt2/4$ with centers $\{1/4,3/4\}^2$. The five points
\[
 V_4=\{(0,0),(0,1),(1,0),(1,1),(1/2,1/2)\}
\]
have pairwise distances at least $2r$. Four disks of smaller radius cannot cover them, so $R_4(V_4)=r_4=r$. Four or fewer points can each be assigned a center at radius zero.

For uniqueness, every disk in an optimal cover contains exactly one square corner, since $2r<1$. A disk containing $(0,0)$, with center $(a,b)\in Q$, cannot meet either opposite edge. Its total covered length along the two adjacent edges is at most
\[
 a+\sqrt{r^2-b^2}+b+\sqrt{r^2-a^2}\le2\sqrt2\,r=1.
\]
The four disks cover the boundary of length 4, forcing equality for each. Equality in $x+\sqrt{r^2-x^2}\le\sqrt2\,r$ forces $a=b=r/\sqrt2=1/4$. Reflecting gives the remaining three centers.}
\clearpage
\section{The case \texorpdfstring{$p=5$}{p=5}}\label{app:p5}

\Lemma{\label{lem:descent}Let $F=(f_1,\ldots,f_p)\in Q^p$ cover $Q$ at radius $r>0$, and let
\[
 K=\{v\in Q:\min_j\|v-f_j\|=r\}.
\]
If vectors $u_j\in\R^2$ satisfy, for every $v\in K$,
\begin{equation}\label{descentcondition}
 \exists j:\quad \|v-f_j\|=r,\qquad (v-f_j)\cdot u_j>0,
\end{equation}
then $R_p(V)<r$ for every nonempty finite $V\subseteq Q$.}
\proof{For a point $v\in K$, choose $j$ as in \eqref{descentcondition}. Then
\[
 \|v-f_j-\epsilon u_j\|^2
 =r^2-2\epsilon(v-f_j)\cdot u_j+\epsilon^2\|u_j\|^2<r^2
\]
for sufficiently small $\epsilon>0$. For $v\notin K$, strict coverage at $\epsilon=0$ persists by continuity. Finiteness of $V$ permits a common $\epsilon>0$; taking the maximum over $V$ gives a radius strictly below $r$. Projection of the moved centers onto $Q$ cannot increase the distances.}

\Theorem{\label{thm:p5}Let $r$ be the smallest positive root of
\[
 P_5(r)=65536r^6+8192r^5+256r^4-10240r^3+352r^2-672r+425.
\]
Then $r_5=r$ and $m_5=\infty$.}
\proof{By \citet[Theorem 5]{HM97}, $r_5\ge r$. Define
\begin{align*}
 a&=-\frac{1327104r^5+489472r^4-637376r^3-487312r^2+62988r+20981}{148352},\\
 b&=-\frac{1523712r^5-141312r^4-116416r^3-78736r^2+55836r-31371}{74176}.
\end{align*}
The algebraic certificate (\archive{25078432}, \nolinkurl{P5RootCertificate.lean} and \nolinkurl{PcenterP5.lean}, declaration \nolinkurl{p5_exact_smallest_root_parameters_exist} in namespace \nolinkurl{PcenterP5}) proves
\begin{gather}
 a^2+b^2=r^2,\quad (1/4)^2+(1/2-b)^2=r^2,\quad
 (1/2-2a)^2+(2b-r)^2=r^2,\label{p5eqs}\\
 \begin{aligned}
 0.148247326390&\le a\le0.148247326430,\\
 0.290522730210&\le b\le0.290522730215,\\
 0.326160584003987&\le r\le0.326160584003988.
 \end{aligned}\label{p5bounds}
\end{gather}
All decimal endpoints here and below are exact rational numbers.

Set
\begin{equation*}
 \begin{array}{lll}
 f_1=(1/4,1/2+b),& f_2=(3/4,1/2+b),& f_3=(a,b),\\
 f_4=(1/2,2b-r),& f_5=(1-a,b).&
 \end{array}
\end{equation*}
Let $z=(1/3,1/2)$, $z'=(2/3,1/2)$. The left half of $Q$ is partitioned into the three polygons below (vertices in boundary order):
\begin{center}
\begin{tabular}{cl}
\toprule
Center & Vertices \\
\midrule
$f_1$ & $(0,2b),z,(1/2,2b),(1/2,1),(0,1)$\\
$f_3$ & $(0,0),(2a,0),z,(0,2b)$\\
$f_4$ & $(2a,0),(1/2,0),(1/2,2b),z$\\
\bottomrule
\end{tabular}
\end{center}
Reflection in $x=1/2$ gives the other half. By \eqref{p5eqs}, the polygon vertices other than $z,z',(1/2,0)$ are at distance $r$ from their assigned centers. By \eqref{p5bounds}, $z$ is strictly within all three assigned disks: the squared distances are less than $0.092,0.079,0.088$, respectively for $f_1,f_3,f_4$, whereas $r^2>0.106$. Also $0<2b-r<r$. Convexity of disks gives $r_5\le r$; strict convexity of squared distance gives
\begin{align*}
 K\subseteq \{&(0,0),(1,0),(0,1),(1,1),(0,2b),(1,2b),\\
              &(1/2,1),(1/2,2b),(2a,0),(1-2a,0)\}.
\end{align*}
Thus $r_5=r$. Choose
\[
 (u_1,u_2,u_3,u_4,u_5)=
 ((-1,-0.648),(-0.381,1),(-1,-1),(1,0.35),(1,-0.117)).
\]
For the ten candidate points, the following table gives an incident center and its positive scalar product. Positivity follows from \eqref{p5bounds}.
\begin{center}
\begin{tabular}{cll}
\toprule
$v$ & Center & $(v-f_j)\cdot u_j$\\
\midrule
$(0,1)$ & $f_1$ & $1/4-0.648(1/2-b)$\\
$(0,2b)$ & $f_1$ & $1/4+0.648(1/2-b)$\\
$(1,1)$ & $f_2$ & $1/2-b-0.381/4$\\
$(1/2,1)$ & $f_2$ & $1/2-b+0.381/4$\\
$(0,0)$ & $f_3$ & $a+b$\\
$(2a,0)$ & $f_3$ & $b-a$\\
$(1/2,2b)$ & $f_4$ & $0.35r$\\
$(1-2a,0)$ & $f_4$ & $1/2-2a-0.35(2b-r)$\\
$(1,0)$ & $f_5$ & $a+0.117b$\\
$(1,2b)$ & $f_5$ & $a-0.117b$\\
\bottomrule
\end{tabular}
\end{center}
Lemma~\ref{lem:descent} gives $R_5(V)<r$ for every nonempty finite $V\subseteq Q$.}
\begin{figure}[H]
\centering
\begin{tikzpicture}[scale=3.8,>=stealth]
\def\aa{0.1482473264}\def\bb{0.2905227302}\def\rr{0.3261605840}
\draw[thick] (0,0) rectangle (1,1);
\begin{scope}\clip (0,0) rectangle (1,1);
\foreach \x/\y in {0.25/{0.5+\bb},0.75/{0.5+\bb},\aa/\bb,0.5/{2*\bb-\rr},{1-\aa}/\bb}{\draw[gray] (\x,\y) circle[radius=\rr];}
\end{scope}
\draw[densely dashed] (0,{2*\bb}) -- (1/3,0.5) -- (0.5,{2*\bb}) -- (2/3,0.5) -- (1,{2*\bb});
\draw[densely dashed] ({2*\aa},0) -- (1/3,0.5) ( {1-2*\aa},0) -- (2/3,0.5);
\draw[densely dashed] (0.5,0)--(0.5,1);
\foreach \x/\y/\lab/\pos in {0.25/{0.5+\bb}/1/above,0.75/{0.5+\bb}/2/above,\aa/\bb/3/below,0.5/{2*\bb-\rr}/4/below,{1-\aa}/\bb/5/below}{\fill (\x,\y) circle(0.45pt) node[\pos,font=\small] {$f_\lab$};}
\foreach \x/\y in {0/0,1/0,0/1,1/1,0/{2*\bb},1/{2*\bb},0.5/1,0.5/{2*\bb},{2*\aa}/0,{1-2*\aa}/0}{\fill[black] (\x,\y) circle(0.75pt);}
\fill (1/3,0.5) circle(0.45pt);\fill (2/3,0.5) circle(0.45pt);\node[above left,font=\small] at (1/3,0.5) {$z$};\node[above right,font=\small] at (2/3,0.5) {$z'$};
\end{tikzpicture}
\caption{Five centers, candidate contacts, and polygon partition.}
\end{figure}
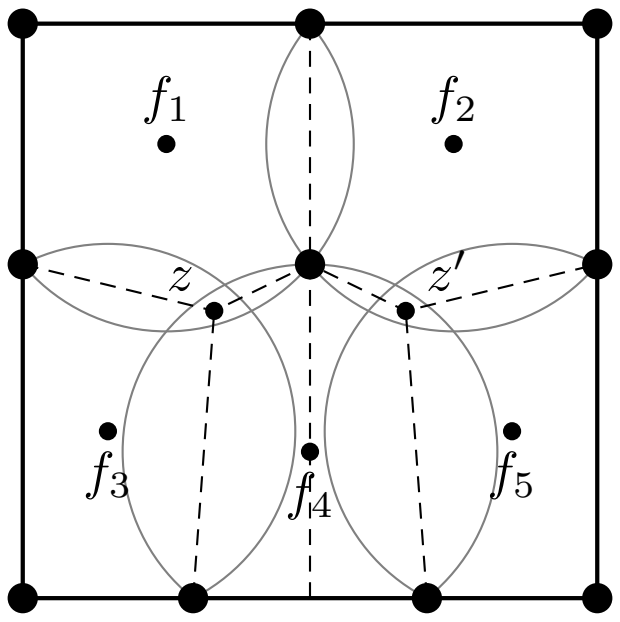
\noindent\textit{Formal certificate.} \archive{25078432}, \nolinkurl{PcenterP5.lean}: the final declaration \nolinkurl{p5_nonattainment_exact_radius_with_published_optimality} uses the single external axiom from \citet{HM97}.

\clearpage
\section{The case \texorpdfstring{$p=6$}{p=6}}\label{app:p6}
\Theorem{\label{thm:p6}Let $P_6(r)=\sum_{k=0}^{26}c_k r^{2k}$, with coefficients in Table~\ref{tab:p6coeff}. There is exactly one root $\alpha_6$ in
\[
 J_6=[0.2987270622369191,0.2987270622369192].
\]
Then $r_6=\alpha_6$ and $m_6=\infty$.}
\begin{table}[H]
\centering
\caption{Exact coefficients of $P_6$ (\archive{25078435}).}\label{tab:p6coeff}
\small
\setlength{\tabcolsep}{4pt}
\begin{tabular}{rr@{\qquad}rr}\toprule
$k$&$c_k$&$k$&$c_k$\\\midrule
0&$70556640625$&14&$12801795791889424996180992$\\
1&$-5762421875000$&15&$-35908174308785801878306816$\\
2&$225278951562500$&16&$86285126265400164157120512$\\
3&$-5703051277750000$&17&$-173942988925278900292550656$\\
4&$106014873382340000$&18&$276544278018037916049178624$\\
5&$-1541907874402756800$&19&$-196340976449037000738865152$\\
6&$18147239517089528416$&20&$-14725636311941780880162816$\\
7&$-176249085639503139840$&21&$-267434704167110196796588032$\\
8&$1430038778302088491648$&22&$54549319267072232036499456$\\
9&$-9762361232574570924800$&23&$-26408604639265908464812032$\\
10&$56290606661884343957504$&24&$32231376434429910828711936$\\
11&$-275128954117684985719808$&25&$-7761789272975128657920000$\\
12&$1145212270252728961751296$&26&$513567385819545600000000$\\
13&$-4090950677420073517967360$&&\\
\bottomrule\end{tabular}
\end{table}
\proof{(Computer-assisted.) Let $x=(a,u,c,v,R)$ be the isolated solution of the contact and stationarity equations
\begin{align*}
 a^2+(1-u)^2&=R^2,& (a-c+1/2)^2+(1-v)^2&=R^2,\\
 (1-c)^2+(u-1/2)^2&=R^2,&(1-2a-c)^2+(1/2+u-2v)^2&=R^2,\\
 g(a,u,c,v)&=0,
\end{align*}
where
\begin{align*}
 g={}&8a^2u^2-24a^2uv+8a^2u+12a^2v-6a^2-16acu^2+16acuv\\
 &+20acu-8acv^2+4acv-14ac+12au^2-8auv-20au+8av^2-8av+15a\\
 &+8c^2u^2-24c^2uv+4c^2u+24c^2v-12c^2-12cu^2+40cuv-10cu\\
 &-40cv+22c+4u^2-16uv+6u+16v-10.
\end{align*}
The isolating box is $\|x-M/10^{50}\|_\infty\le10^{-40}$, with the exact integer vector
\begin{align*}
 M=(&14164494363541019153198624419244764782230119213273,\\
 &73698941531713663294271705102884373233123783465141,\\
 &81813775889332635527133875342209785628708636582494,\\
 &75898517913822136090559479664627018030934156148368,\\
 &29872706223691915876730486837455698996259748493570).
\end{align*}
The six centers are the following three points and their reflections in the square center:
\[
 (a,u),\quad(a+c-1/2,v),\quad(c,3/2-u).
\]
The formal proof in \archive{25078435} establishes the following: the solution in the box exists and is unique (\nolinkurl{P6E.C0}); the centers cover $Q$ at $R$ (\nolinkurl{P6E.cover}); the polynomial vanishes at $R$ and has no other root in $J_6$ (\nolinkurl{P6E.bridge}).

The global certificate \nolinkurl{P6E.locRt2} places every six-disk cover at radius at most $0.298727065$, after square symmetry and relabeling, in the product of six closed coordinate boxes of half-width $1/2000$ about the points
\[
 \frac{1}{10^6}\{(141645,736989),(459783,758985),(818138,763011),
\]
\[
 (858355,263011),(540217,241015),(181862,236989)\}.
\]
These are the formal localization boxes \nolinkurl{P6R.msBox}, not a uniqueness assertion.
The near-field lower bound \nolinkurl{P6E.NF}, obtained by the stress and moving-witness inequalities, excludes every smaller radius in the localized boxes. A putative cover below $R$ is necessarily below the localization threshold. This gives the unrestricted lower bound \nolinkurl{P6E.lowerPlane}. The strict finite-demand result \nolinkurl{P6E.finite_lt} gives $R_6(V)<R$ for every finite nonempty $V\subseteq Q$. Combining these statements gives the theorem (\nolinkurl{P6E.final}).}
\noindent\textit{Formal certificate.} \nolinkurl{Research/ExactOptimalityP6/P6EMain.lean} checks the 452,646 localization instructions in 972 segments, the algebraic root and stress bounds, and the finite-demand perturbation. The independent earlier nonattainment theorem is \nolinkurl{P6M.p6_finite_nonattainment} in \nolinkurl{Research/NonAttainmentP6/P6Main.lean}. Root uniqueness is not a claim of global configuration uniqueness.
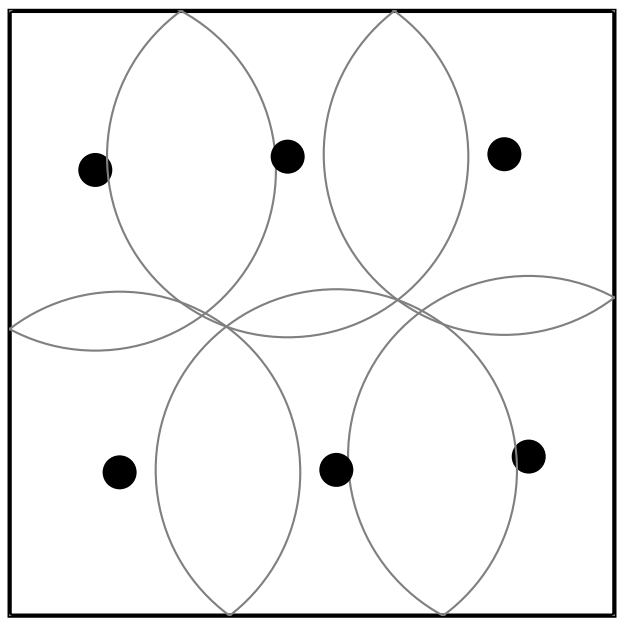
\begin{figure}[H]
\centering
\begin{tikzpicture}[scale=4.0]
\pgfmathsetmacro{\aa}{0.1416449436354102}\pgfmathsetmacro{\uu}{0.7369894153171366}
\pgfmathsetmacro{\cc}{0.8181377588933264}\pgfmathsetmacro{\vv}{0.7589851791382214}
\pgfmathsetmacro{\rr}{0.2987270622369192}
\draw[thick] (0,0) rectangle (1,1);
\begin{scope}\clip (0,0) rectangle (1,1);
\foreach \x/\y in {\aa/\uu,{\aa+\cc-0.5}/\vv,\cc/{1.5-\uu},{1-\aa}/{1-\uu},{1.5-\aa-\cc}/{1-\vv},{1-\cc}/{\uu-0.5}}{\draw[gray] (\x,\y) circle[radius=\rr];\fill (\x,\y) circle(0.8pt);}
\end{scope}
\end{tikzpicture}
\caption{Six-center configuration (coordinates rounded for illustration).}
\end{figure}
\clearpage
\section{The case \texorpdfstring{$p=7$}{p=7}}\label{app:p7}
\Theorem{\label{thm:p7}Let $r=(\sqrt7-1)/6$, $a=1-2r$, $b=a/2$, and $q=a/4$. Define $V_7=C\cup S\cup I$ by
\begin{align*}
 C={}&\{0,1\}^2,\\
 S={}&(\{0,1\}\times\{a,1-a\})\cup(\{a,1-a\}\times\{0,1\}),\\
 I={}&\{(b,1/2),(1-b,1/2),(1/2,b),(1/2,1-b)\}.
\end{align*}
Then $R_7(V_7)=r_7=r$.}
\proof{Place the seven centers at
\[
 F=\{(1/4,q),(3/4,q),(0,1/2),(1/2,1/2),(1,1/2),(1/4,1-q),(3/4,1-q)\}.
\]
Since $r+2q=1/2$ and $r^2=1/16+q^2$, the disks centered at $(1/4,q)$ and $(0,1/2)$ cover the vertical segment $[0,1/2]$ at each $x\in[0,1/4]$ if
\[
 \sqrt{r^2-x^2}+\sqrt{r^2-(1/4-x)^2}\ge r+q.
\]
The left side is concave in $x$ and equals $r+q$ at both endpoints. Reflection about $x=1/4$, then $x=1/2$ and $y=1/2$, gives $r_7\le r$.

Let $H$ be the graph on $V_7$ with edges $vw$ when $\|v-w\|<2r$. The identities
\[
 1-a=2r,\quad 1/2-b=r,\quad 1/4+b^2=4r^2,\quad
 2a^2-4r^2=(38-14\sqrt7)/9>0
\]
determine the edges of $H$. Each corner is adjacent only to the two nearest side points. Each side's two points and its nearest interior point form a triangle; these are the only triangles. The interior points induce a four-cycle. No clique has four vertices.

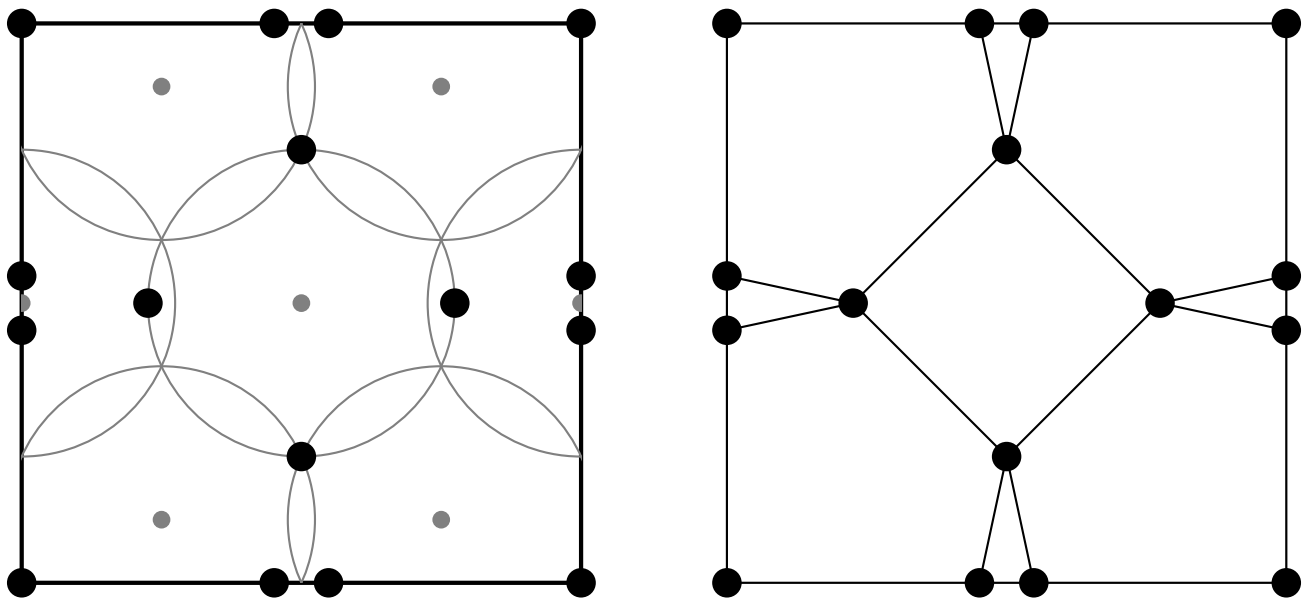
\begin{figure}[H]
\centering
\begin{tikzpicture}[scale=3.7]
\pgfmathsetmacro{\rr}{(sqrt(7)-1)/6}\pgfmathsetmacro{\aa}{1-2*\rr}\pgfmathsetmacro{\bb}{\aa/2}\pgfmathsetmacro{\qq}{\aa/4}
\draw[thick] (0,0) rectangle (1,1);
\begin{scope}\clip (0,0) rectangle (1,1);
\foreach \x/\y in {0.25/\qq,0.75/\qq,0/0.5,0.5/0.5,1/0.5,0.25/{1-\qq},0.75/{1-\qq}}{\draw[gray] (\x,\y) circle[radius=\rr];\fill[gray] (\x,\y) circle(0.45pt);}
\end{scope}
\foreach \x in {0,1}{\foreach \y in {0,1,\aa,{1-\aa}}{\fill (\x,\y) circle(0.75pt);}}
\foreach \y in {0,1}{\foreach \x in {\aa,{1-\aa}}{\fill (\x,\y) circle(0.75pt);}}
\foreach \x/\y in {\bb/0.5,{1-\bb}/0.5,0.5/\bb,0.5/{1-\bb}}{\fill (\x,\y) circle(0.75pt);}
\end{tikzpicture}\qquad
\begin{tikzpicture}[scale=3.7]
\pgfmathsetmacro{\aa}{1-2*(sqrt(7)-1)/6}\pgfmathsetmacro{\bb}{\aa/2}
\draw[gray!35] (0,0) rectangle (1,1);
\foreach \x in {0,1}{\draw (\x,0)--(\x,\aa) (\x,1)--(\x,{1-\aa});}
\foreach \y in {0,1}{\draw (0,\y)--(\aa,\y) (1,\y)--({1-\aa},\y);}
\draw (0,\aa)--(0,{1-\aa})--(\bb,0.5)--cycle;
\draw (1,\aa)--(1,{1-\aa})--({1-\bb},0.5)--cycle;
\draw (\aa,0)--({1-\aa},0)--(0.5,\bb)--cycle;
\draw (\aa,1)--({1-\aa},1)--(0.5,{1-\bb})--cycle;
\draw (\bb,0.5)--(0.5,\bb)--({1-\bb},0.5)--(0.5,{1-\bb})--cycle;
\foreach \x in {0,1}{\foreach \y in {0,1,\aa,{1-\aa}}{\fill (\x,\y) circle(0.75pt);}}
\foreach \y in {0,1}{\foreach \x in {\aa,{1-\aa}}{\fill (\x,\y) circle(0.75pt);}}
\foreach \x/\y in {\bb/0.5,{1-\bb}/0.5,0.5/\bb,0.5/{1-\bb}}{\fill (\x,\y) circle(0.75pt);}
\end{tikzpicture}
\caption{Seven-disk covering and $V_7$ (left); the graph $H$ (right).}
\end{figure}
If seven disks of radius $r'<r$ cover $V_7$, assignment to disks partitions $H$ into at most seven cliques. If $t$ of the cliques are triangles, $16\le14+t$; hence $2\le t\le4$.
If $t=2$, the remaining ten vertices must form five pairs. Adjacent triangles isolate their common corner; opposite triangles force the four corners to use the four remaining side points, leaving two nonadjacent interior points.
If $t=3$, two isolated corners remain; the other five vertices need at least three further cliques, exceeding four available cliques.
If $t=4$, four mutually nonadjacent corners remain, requiring eight cliques in total.
All cases are impossible. Hence $r\le R_7(V_7)\le r_7\le r$.}

\Theorem{\label{thm:p7min}If $V\subseteq Q$ and $0<|V|\le15$, then
\[
 R_7(V)\le \frac{1371}{5000}<r_7.
\]
Consequently, $m_7=16$.}
\proof{Put $s=1371/5000$. The three rational layouts in Table~\ref{tab:p7layouts}, acted on by the square symmetries $T(x,y)=(1-y,x)$ and $S(x,y)=(1-x,y)$, generate 16 layouts:
\[
 \mathcal L=\{T^k A,T^k C:k=0,1,2,3\}\cup\{T^k B,T^k SB:k=0,1,2,3\}.
\]
\begin{table}[H]
\centering
\caption{Rational seven-center layouts (coordinates divided by $1000$).}\label{tab:p7layouts}
\begin{tabular}{ccc}\toprule $A$&$B$&$C$\\\midrule
$(399,148)$&$(811,803)$&$(127,764)$\\
$(811,190)$&$(811,409)$&$(133,239)$\\
$(71,484)$&$(249,113)$&$(534,940)$\\
$(545,565)$&$(387,467)$&$(523,542)$\\
$(979,648)$&$(82,740)$&$(514,48)$\\
$(235,871)$&$(749,106)$&$(932,749)$\\
$(735,957)$&$(394,853)$&$(906,237)$\\\bottomrule
\end{tabular}
\end{table}
For each pair of distinct layouts $L,L'$, the 14 disks centered in $L\cup L'$ cover $Q$ at radius $s$. The exact certificate is as follows. For a dyadic square
\[
 D_{n,i,j}=[i/n,(i+1)/n]\times[j/n,(j+1)/n],\quad n=2^k,
\]
and a center $(c_x,c_y)/1000$, set
\begin{align*}
 d_x&=\max\{|1000i-nc_x|,|1000(i+1)-nc_x|\},\\
 d_y&=\max\{|1000j-nc_y|,|1000(j+1)-nc_y|\}.
\end{align*}
The square lies in the disk if
\begin{equation}\label{p7dyadic}25(d_x^2+d_y^2)\le1371^2n^2.\end{equation}
Starting with $D_{1,0,0}$, accept a square if some center satisfies \eqref{p7dyadic}; otherwise subdivide into four equal squares. All $\binom{16}{2}=120$ pairs are accepted at depth at most ten (9,156 terminal squares in total). The integer certificate and its soundness are checked in \nolinkurl{P7Minimality.lean}, declarations \nolinkurl{P7.certificate}, \nolinkurl{P7.checkBox_sound} and \nolinkurl{P7.two_layouts_cover} (\archive{25078437}).

For each $L\in\mathcal L$, let $U_L=\{x\in Q:\min_{f\in L}\|x-f\|>s\}$. Pairwise coverage gives $U_L\cap U_{L'}=\varnothing$ for $L\ne L'$. If no layout covers $V$, every $U_L$ contains a distinct point of $V$, so $|V|\ge16$, a contradiction. Finally $(1+6s)^2<7$, giving $s<r$. Theorem~\ref{thm:p7} yields $m_7=16$.}
\noindent\textit{Formal certificate.} The universal bound and its strict separation are verified by \nolinkurl{P7.every_fifteen_points} and \nolinkurl{P7.rational_bound_strict}. Independently, exact rational Voronoi calculations in the same archive give
\[
 \max_{L\ne L'}\max_{x\in Q}\min_{f\in L\cup L'}\|x-f\|^2
 =\frac{481}{6400}<\left(\frac{1371}{5000}\right)^2.
\]

\clearpage
\section{The case \texorpdfstring{$p=8$}{p=8}}\label{app:p8}
\Theorem{\label{thm:p8}Let $P_8(r)=\sum_{k=0}^{28}c_k r^k$, with coefficients in Table~\ref{tab:p8coeff}. There is a unique zero $\alpha_8$ in
\[
 J_8=[6507502647/25000000000,\,2603001059/10000000000].
\]
Then $r_8=\alpha_8$ and $m_8=\infty$.}
\begin{table}[H]
\centering
\caption{Coefficients of the eight-disk polynomial \citep{MS96}.}\label{tab:p8coeff}
\small
\begin{tabular}{rr@{\qquad}rr@{\qquad}rr}\toprule
$k$&$c_k$&$k$&$c_k$&$k$&$c_k$\\\midrule
0&16&10&-156419796&20&25000870912\\
1&-448&11&-85939696&21&495949447168\\
2&5312&12&1520647364&22&-104762015744\\
3&-42400&13&-1614074304&23&-583206961152\\
4&275368&14&-2118065856&24&-187925004288\\
5&-1149520&15&4165942016&25&974294876160\\
6&1983264&16&-20361006976&26&-69986156544\\
7&1454904&17&48683897856&27&-684913065984\\
8&-9608359&18&60092338176&28&309841625088\\
9&40979416&19&-266335027200&&\\\bottomrule
\end{tabular}
\end{table}
\proof{(Computer-assisted.) Write $\mathcal C_p(W,F,s)$ for
\[
 s\ge0\quad\land\quad\forall v\in W\ \exists j\le p:\ \|v-f_j\|^2\le s^2.
\]
The formal development in \archive{25078439} establishes the following statements for its algebraic radius $\widehat r$ (\nolinkurl{P8E.R8}):
\begin{align}
 &\widehat r\in J_8,\quad P_8(\widehat r)=0,\quad
 \forall t\in J_8:\ P_8(t)=0\Longrightarrow t=\widehat r;\label{p8root}\\
 &\exists F\in Q^8:\ \mathcal C_8(Q,F,\widehat r);\label{p8upper}\\
 &\forall F\in(\R^2)^8\ \forall s:\ \mathcal C_8(Q,F,s)\Longrightarrow s\ge\widehat r;\label{p8lower}\\
 &\forall V\subseteq Q,\ 0<|V|<\infty:\ R_8(V)<R_8(Q).\label{p8strict}
\end{align}
The corresponding audited declarations are, respectively, \nolinkurl{P8E.bridge}, \nolinkurl{P8E.U}, \nolinkurl{P8E.L}, and \nolinkurl{P8E.N2}. Equation~\eqref{p8root} identifies $\widehat r=\alpha_8$; \eqref{p8upper}--\eqref{p8lower} imply $r_8=\alpha_8$; \eqref{p8strict} implies $m_8=\infty$. The certificate reduction is recorded below.}

\smallskip
\noindent\textit{Certificate reduction.} Rational interval arithmetic and a contraction map prove that the five-variable system has exactly one zero in its certified box (\nolinkurl{P8E.C0}); exact polynomial identities give \eqref{p8root}. Geometric coverage gives \eqref{p8upper}. Certified branch-and-bound localizes possible covers up to symmetry and relabeling; positive-weight stress and near-field inequalities give \eqref{p8lower}. Localization and strict perturbation give \eqref{p8strict}. The 277 Lean modules (632 frontier regions; 2,242,850 search nodes) check these reductions and their data. The audited declarations depend only on standard Lean axioms. Files: \nolinkurl{Research/ExactOptimalityP8/P8EMain.lean} and \nolinkurl{Research/AttainmentP8/cert/P8Cert/Final.lean} (\archive{25078439}). The archived certificate is integral to the proof. The uniqueness statement concerns the isolated algebraic root, not the set of all optimal facility configurations.

\clearpage
\section{The case \texorpdfstring{$p=9$}{p=9}}\label{app:p9}
\Theorem{\label{thm:p9}Let $(a,b,c,k,t)$ be the unique real solution in the box $\|x-M/10^{25}\|_\infty\le10^{-20}$ of
\begin{align*}
 a^2+(1/2-b)^2/4&=t,& b^2+c^2&=t,\\
 k^2+(1/2-2a)^2&=t,& (2b-k)^2+(1/2-2c)^2&=t,
\end{align*}
\begin{multline*}
 16ab^2c-8abck-8abc-8abk+16ack^2+4ack\\
 {}-4b^2c+2bck+2bc-ck=0,
\end{multline*}
where
\begin{align*}
 M=(&1434279479829035245085390,1387697896827959256213709,\\
 &1842181802793414222985732,881077941472857645636994,\\
 &531933924740393514302257).
\end{align*}
Then $r_9=\sqrt t$ and $m_9=\infty$.}
\proof{(Computer-assisted.) The exact root certificate in \archive{25078443} (\nolinkurl{P9.C0}) uses the map $\Phi(x)=x-B\operatorname{sys}(x)$ for an explicit invertible rational matrix $B$, where $\operatorname{sys}$ is the vector of left sides minus right sides of the five equations. On the stated box, the rational polynomial slope matrix $S$ satisfies $\operatorname{sys}(x)-\operatorname{sys}(y)=S(x,y)(x-y)$, and
\[
 \|I-BS(x,y)\|_\infty\le10^{-17},\qquad
 \|B\operatorname{sys}(M/10^{25})\|_\infty\le10^{-25}.
\]
The map preserves the box and is a contraction; its unique fixed point is the unique system zero there. In particular $t>0$. Put $r=\sqrt t$.

The formal constructive covering statement \nolinkurl{P9.U} gives $F\in Q^9$ with $\mathcal C_9(Q,F,r)$. For a radius $s<r<1/4$, the nine anchor points $\{0,1/2,1\}^2$ have pairwise distances at least $1/2>2s$; hence each must be assigned a distinct disk. This reduces the unrestricted competing-center problem to bounded anchor regions (projection onto $Q$ is valid). The certified global localization, followed by the near-field stress identity and moving-witness inequalities, yields \nolinkurl{P9.L}:
\[
 \forall F\in(\R^2)^9,\ \mathcal C_9(Q,F,s)\ \Longrightarrow\ s\ge r.
\]
Thus $r_9=r$ (\nolinkurl{P9.main}). The exact finite-demand improvement theorem \nolinkurl{P9.N1} yields
\[
 \forall V\subseteq Q,\quad 0<|V|<\infty\ \Longrightarrow\ R_9(V)<r,
\]
and hence $m_9=\infty$ (\nolinkurl{P9.nonatt}).}
\noindent\textit{Formal certificate.} \nolinkurl{cert/P9Cert/Final.lean} and its 56-module dependency library check the 2,892 frontier regions, 399,264 exact branch-and-bound nodes and 6,648 certificate theorems. The root and certificate are integral to the proof (\archive{25078443}). Uniqueness of the isolated system solution does not imply uniqueness among all area-optimal configurations.
\clearpage
\section{The case \texorpdfstring{$p=10$}{p=10}}\label{app:p10}
\Theorem{\label{thm:p10}Let
\[
 r=\frac{4\sqrt3-3}{18},\qquad a=\frac{3-\sqrt3}{9},\qquad b=\frac16.
\]
Then $r_{10}=r$ and $m_{10}=\infty$.}
\proof{Define three rows of centers, in increasing horizontal order:
\[
 D_i=((2i+1)b,a),\quad U_i=((2i+1)b,1-a)\quad(i=0,1,2),\qquad
 H_j=(2jb,1/2)\quad(j=0,1,2,3).
\]
As $r^2=a^2+b^2$ and $r+2a=1/2$, for $0\le t\le b$ the concave function
\[
 h(t)+h(b-t),\qquad h(t)=\sqrt{r^2-t^2},
\]
is at least $r+a=1/2-a$, with equality only at the endpoints. In each horizontal subinterval between consecutive multiples of $b$, the nearest bottom and middle centers have horizontal distances $t,b-t$ in some order. The associated vertical disk intervals reach $y=0$ and $y=1/2$ and overlap or meet. Reflection gives $r_{10}\le r$.

The reverse inequality is the archived formal theorem \nolinkurl{P10Optimality.global_lower_bound} (\archive{25078445}). Its reduction is given after the proof. Thus $r_{10}=r$.

Strict concavity and the bottom interval's strict coverage of the bottom edge except at horizontal distance $b$ give the following containing set for $K$ in the lower half of $Q$:
\[
 B_j=(2jb,0),\quad L_j=(2jb,2a)\quad(j=0,1,2,3),\qquad
 M_i=((2i+1)b,1/2-a)\quad(i=0,1,2).
\]
The upper half has the reflected points (denoted by primes). In increasing horizontal order, choose the displacement vectors
\[
 \begin{array}{c|l}
 \text{Row}&\text{Vectors}\\\hline
 D&(-1,0),(0,-1),(1,0)\\
 H&(0,1),(0,-1),(0,-1),(0,1)\\
 U&(0,1),(0,-1),(0,1)
 \end{array}
\]
At every listed point $v$, the center and scalar product in Table~\ref{tab:p10contacts} satisfy \eqref{descentcondition}. By Lemma~\ref{lem:descent}, $R_{10}(V)<r$ for every nonempty finite $V\subseteq Q$.}
\begin{table}[H]
\centering
\caption{Incident centers and positive scalar products for ten centers.}\label{tab:p10contacts}
\begin{tabular}{lll}\toprule
Points in index order& Selected centers & $(v-f)\cdot u_f$\\\midrule
$B_0,\ldots,B_3$ & $D_0,D_1,D_1,D_2$ & $b,a,a,b$\\
$L_0,\ldots,L_3$ & $D_0,H_1,H_2,D_2$ & $b,r,r,b$\\
$M_0,\ldots,M_2$ & $H_1,H_1,H_2$ & $a,a,a$\\
$B'_0,\ldots,B'_3$ & $U_0,U_0,U_2,U_2$ & $a,a,a,a$\\
$L'_0,\ldots,L'_3$ & $H_0,U_1,U_1,H_3$ & $r,a,a,r$\\
$M'_0,\ldots,M'_2$ & $H_0,U_1,H_3$ & $a,r,a$\\\bottomrule
\end{tabular}
\end{table}
\begin{figure}[H]
\centering
\begin{tikzpicture}[scale=5.0,>=stealth]
\pgfmathsetmacro{\aa}{(3-sqrt(3))/9}\pgfmathsetmacro{\rr}{(4*sqrt(3)-3)/18}
\draw[thick] (0,0) rectangle (1,1);
\begin{scope}\clip (0,0) rectangle (1,1);
\foreach \i in {0,1,2}{\foreach \y in {\aa,{1-\aa}}{\draw[gray] ({(2*\i+1)/6},\y) circle[radius=\rr];}}
\foreach \j in {0,1,2,3}{\draw[gray] ({\j/3},0.5) circle[radius=\rr];}
\end{scope}
\foreach \j in {0,1,2,3}{\foreach \y in {0,1,{2*\aa},{1-2*\aa}}{\fill ({\j/3},\y) circle(0.75pt);}}
\foreach \i in {0,1,2}{\foreach \y in {{0.5-\aa},{0.5+\aa}}{\fill ({(2*\i+1)/6},\y) circle(0.75pt);}}
\foreach \i/\dx/\dy in {0/-1/0,1/0/-1,2/1/0}{\fill ({(2*\i+1)/6},\aa) circle(0.45pt);\draw[->,thick] ({(2*\i+1)/6},\aa)--++({0.07*\dx},{0.07*\dy});}
\foreach \i/\dy in {0/1,1/-1,2/1}{\fill ({(2*\i+1)/6},{1-\aa}) circle(0.45pt);\draw[->,thick] ({(2*\i+1)/6},{1-\aa})--++(0,{0.07*\dy});}
\foreach \j/\dy in {0/1,1/-1,2/-1,3/1}{\fill ({\j/3},0.5) circle(0.45pt);\draw[->,thick] ({\j/3},0.5)--++(0,{0.07*\dy});}
\end{tikzpicture}
\caption{Ten-center covering, candidate contacts, and displacement directions.}
\end{figure}
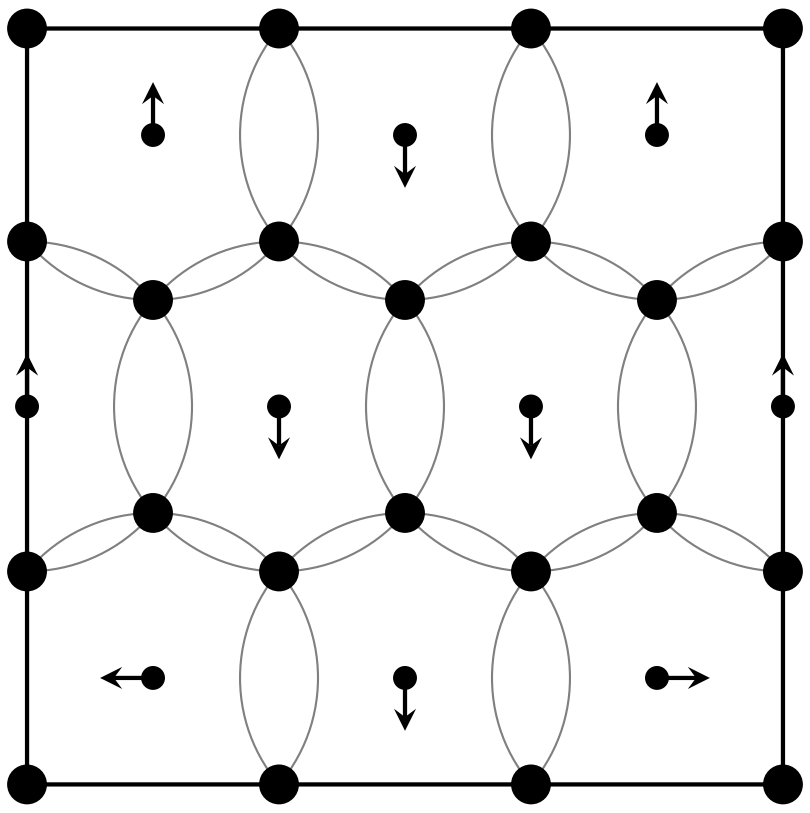
\noindent\textit{Global lower-bound certificate.} Suppose $s<r$ is feasible. Projection permits centers in $Q$. Since $2s<1/2$, the nine points of $\{0,1/2,1\}^2$ require distinct disks. Denote the remaining center by $E$, and let $\bar r=218240/10^6>r$. Exact boundary certificates with 209 and 349 rational witnesses exclude $E$ in the corner and side strips of width $\bar r$ (\nolinkurl{P10Cert.G1excl}, \nolinkurl{P10Cert.G2excl}). Reflections reduce to $E\in(\bar r,1/2]^2$.

The 18 certified product neighborhoods have two orientations. In the horizontal orientation, let $h_j,k_j$ ($j=0,\ldots,3$) be the heights of the four lower and upper transition points between the outer and middle rows. The twelve edges from three bottom centers to their adjacent bottom-edge and transition points have lengths at most $s$. Summing their signed horizontal and vertical components and applying the triangle inequality gives
\[
 4+(h_0+2h_1+2h_2+h_3)^2\le144s^2.
\]
Reflection gives $k_0+2k_1+2k_2+k_3\ge6-12\sqrt{s^2-1/36}$. In each certified neighborhood, the corresponding lower and upper transition points are covered by a common middle disk (the neighborhood bounds ensure this pairing); hence $k_j-h_j\le2s$. Summation with weights $(1,2,2,1)$ yields
\[
 6-24\sqrt{s^2-1/36}\le12s
 \quad\Longrightarrow\quad s+2\sqrt{s^2-1/36}\ge1/2
 \quad\Longrightarrow\quad s\ge r.
\]
Here $s\ge1/6$ follows from three disks covering a side. The last implication follows by squaring for $s<r<1/2$ and solving the resulting quadratic. Transposition handles the other orientation (\nolinkurl{profile_H}, \nolinkurl{nbhd_bound}).

Outside all 18 neighborhoods, the exact finite mask relaxation with 1,333 witnesses, 576 cells and 36,828 masks is infeasible (\nolinkurl{P10Cert.G3excl}). Its soundness follows from the vertex enumeration, conservative rounding, mask dominance and exhaustive refutation formalized in \nolinkurl{P10Main.lean}. The 74 refutation chunks and the two boundary certificates are combined in \nolinkurl{lower_of_certs}, giving \nolinkurl{P10Optimality.global_lower_bound}. Together with \nolinkurl{P10Optimality.upper_bound}, this proves \nolinkurl{P10Optimality.exact_p10_global_optimality}, with only standard Lean axioms. The finite-set descent above is analytical, not a Lean declaration (\archive{25078445}).

\end{document}